\documentclass[11pt,reqno]{amsart}
\usepackage[T1]{fontenc}
\usepackage{lmodern,mathtools,amssymb,microtype,needspace,booktabs}
\usepackage[a4paper,margin=29mm,top=24mm,bottom=25mm]{geometry}
\usepackage[hidelinks]{hyperref}
\hypersetup{pdftitle={The Greatest Unsaturated Hintikka Set for Extensional Type Theory},pdfauthor={Alexander Steen},pdfsubject={Categoricity and unsaturated Hintikka sets in extensional type theory},pdfkeywords={extensional type theory, Hintikka sets, categoricity, Henkin models}}
\newtheorem{theorem}{Theorem}[section]
\newtheorem{lemma}[theorem]{Lemma}
\newtheorem{proposition}[theorem]{Proposition}
\newtheorem{corollary}[theorem]{Corollary}
\newtheorem*{elimination}{Corollary}
\theoremstyle{definition}

\theoremstyle{remark}

\newcommand{\U}{\mathcal U}
\newcommand{\Vaux}{\mathcal V}
\newcommand{\Hmax}{H^+}
\newcommand{\ct}{\mathrm{CT}}
\newcommand{\T}{\mathsf T}
\newcommand{\F}{\mathsf F}
\newcommand{\eqc}{\mathsf E}
\newcommand{\nf}[1]{\overline{#1}}
\newcommand{\den}[1]{[\![#1]\!]}
\newcommand{\ruleC}{\vec{\nabla}_c}
\newcommand{\ruleB}{\vec{\nabla}_{\beta\eta}}
\newcommand{\ruleR}{\vec{\nabla}^r_=}
\newcommand{\ruleS}{\vec{\nabla}^s_=}
\newcommand{\ruleP}{\vec{\nabla}_b^+}
\newcommand{\ruleN}{\vec{\nabla}_b^-}
\newcommand{\ruleU}{\vec{\nabla}_f^+}
\newcommand{\ruleW}{\vec{\nabla}_f^-}
\newcommand{\ruleM}{\vec{\nabla}_m}
\newcommand{\ruleD}{\vec{\nabla}_d}
\newcommand{\step}{\rightsquigarrow}
\newcommand{\Th}{\operatorname{Th}}

\title[The greatest unsaturated Hintikka set]{The Greatest Unsaturated Hintikka Set\\ for Extensional Type Theory}
\author{Alexander Steen}
\address{University of Greifswald}
\date{}
\begin{document}
\begin{abstract}
In extensional type theory with equality as the sole logical primitive, Steen's unsaturated acceptable Hintikka sets have a greatest member $\Hmax$ whenever the language admits a closed individual term. The same maximum is obtained from four conditions. A sentence lies outside $\Hmax$ precisely when it leads to $\bot$ by a finite sequence of $\beta\eta$-conversions, Boolean projections and functional instantiations at one fixed argument per type. Thus a single sentence witnesses failure of unsaturated extension. Membership in $\Hmax$ is decidable for effective signatures. Up to isomorphism, $\Hmax$ has a unique extensional Henkin model. It is standard and has one individual. In the presentations of Brown and of Benzmüller, Brown and Kohlhase the unsaturated Hintikka sets have no greatest member.
\end{abstract}
\vspace*{-15pt}
\maketitle
\vspace{-16pt}

\section{Introduction}
We consider Church's simple theory of types~\cite{Church} in the extensional formulation of Andrews~\cite{Andrews72}, with typed equality as the sole primitive logical constant. We assume that the language admits a closed individual term. Unsaturated Hintikka sets arise in completeness proofs in which the construction of a model must precede the establishment of cut admissibility \cite[\S6, Theorem~6.3]{BBK09}. Steen and Benzmüller \cite[Theorems~5.1 and~6.4]{SB} used Brown's construction \cite[Theorem~5.7.17]{Brown} to obtain an extensional Henkin model of each acceptable Hintikka set. They also showed that any negated member forces saturation \cite[Lemma~4.6(b)]{SB}.

We prove that the unsaturated acceptable Hintikka sets have a greatest member $\Hmax$ under inclusion (Theorem~\ref{thm:main}). Although the union of two such sets can violate replacement, the union of \emph{all} such sets is unsaturated and acceptable. In fact, $\Hmax$ is already the greatest set omitting $\bot$ and closed under $\beta\eta$-conversion, projection of Boolean equations and instantiation of functional equations at one fixed argument per type. Up to isomorphism, $\Hmax$ has a unique extensional Henkin model $\U$. It is standard and has exactly one individual.

Specializing Brown's construction gives $\U$ as a common model of all unsaturated acceptable sets. Its theory properly contains $\Hmax$. For example, $\top$ is valid but forces saturation \cite[Lemma~4.6(a)]{SB}. Reinterpreting equality on the frame of $\U$ gives $\Hmax$. A set of sentences has no unsaturated acceptable extension precisely when one of its members leads to $\bot$ by conversion, Boolean projection and functional instantiation at the fixed arguments. Replacement is dispensable.

In Brown's presentation \cite[Definitions~5.5.1 and~5.5.4]{Brown} and in that of Benzmüller, Brown and Kohlhase (BBK) \cite[\S\S2.1, 2.3 and Definition~6.1]{BBKR}, the sets without outermost negation have a greatest member. In Brown's case the negation is external. For his signature of negation and typed equality this greatest set restricts to $\Hmax$. The corresponding BBK set admits every nonzero individual cardinality.

\section{The equational presentation}\label{sec:syntax}
Types are built from $o$ (truth values) and $\iota$ (individuals) by $\to$, associated to the right. $t:\tau$ means $t$ has type $\tau$. Our signature $\Sigma$ has logical constants $\eqc_\tau:\tau\to\tau\to o$, one for each type. All other constants are parameters. We use $\equiv$ for equality in the metalanguage and $\coloneqq$ for definitions. Write $s=^\tau t$ for $\eqc_\tau\,s\,t$, omitting $\tau$ when clear, $\equiv_{\beta\eta}$ for convertibility and $\nf t$ for the $\beta\eta$-normal form of $t$. Let $\ct_\tau$ be the set of closed terms of type $\tau$ over $\Sigma$. A sentence is a member of $\ct_o$. We assume $\ct_\iota\not\equiv\varnothing$.

Put $e\coloneqq \eqc_o$ and $I\coloneqq \lambda p_o.p$. As in \cite[\S4]{SB}, define
\[
 \top\coloneqq(e=e),\qquad K_\top\coloneqq\lambda p_o.\top,\qquad
 \bot\coloneqq(I=K_\top),\qquad {\neg}\coloneqq\lambda p_o.\,(p=^o\bot).
\]
Write $s\ne^\tau t$ for $\neg(s=^\tau t)$. A set $H\subseteq\ct_o$ is \emph{saturated} if $s\in H$ or $\neg s\in H$ for every $s\in\ct_o$ \cite[Definition~4.2]{SB}.

\Needspace{21\baselineskip}
A set $H$ is an \emph{acceptable Hintikka set} if and only if it satisfies the following ten conditions~\cite[Definition~4.1]{SB}. Terms here are closed and well typed. In $u[s]_p$ the position $p$ specifies the occurrence for capture-free replacement. Atomic sentences have a parameter head in $\beta\eta$-normal form. Write $h\vec s$ for $h s_1\cdots s_n$, where $s_i,t_i:\nu_i$.
\[
\begin{array}{@{}l@{\qquad}l@{}}
\ruleC & s\notin H\quad\text{or}\quad \neg s\notin H.\\[3pt]
\ruleB & s\equiv_{\beta\eta}t,\ s\in H\ \Longrightarrow\ t\in H.\\[3pt]
\ruleR & (s\ne^\tau s)\notin H.\\[3pt]
\ruleS & u[s]_p\in H,\ (s=^\tau t)\in H\ \Longrightarrow\ u[t]_p\in H.\\[3pt]
\ruleP & (s=^o t)\in H\ \Longrightarrow\ \{s,t\}\subseteq H\quad\text{or}\quad \{\neg s,\neg t\}\subseteq H.\\[3pt]
\ruleN & (s\ne^o t)\in H\ \Longrightarrow\ \{s,\neg t\}\subseteq H\quad\text{or}\quad \{\neg s,t\}\subseteq H.\\[3pt]
\ruleU & (f=^{\sigma\to\tau}g)\in H\ \Longrightarrow\ (fs=^\tau gs)\in H\quad\text{for every }s\in\ct_\sigma.\\[3pt]
\ruleW & (f\ne^{\sigma\to\tau}g)\in H\ \Longrightarrow\ (fw\ne^\tau gw)\in H\quad\text{for some parameter }w:\sigma.\\[3pt]
\ruleM & \text{For atomic }s,t,\quad \{s,\neg t\}\subseteq H\ \Longrightarrow\ (s\ne^o t)\in H.\\[3pt]
\ruleD & (h\vec s\ne^\tau h\vec t)\in H\ \Longrightarrow\ (s_i\ne^{\nu_i}t_i)\in H\quad\text{for some }1\le i\le n.
\end{array}
\]
For $n\equiv 0$, $\ruleD$ is $\ruleR$.

A \emph{frame} $D\equiv (D_\tau)_\tau$ has nonempty domains with $D_o\equiv \{\F,\T\}$ and $D_{\sigma\to\tau}\subseteq D_\tau^{D_\sigma}$. It is \emph{full} if $D_{\sigma\to\tau}\equiv D_\tau^{D_\sigma}$ for all $\sigma,\tau$. Write $q(a,b)$ for $q(a)(b)$.

An \emph{interpretation} $\mathcal M\equiv (D,J)$ consists of a frame $D$ and an assignment $J(c)\in D_\tau$ to each constant $c:\tau$. Write $\den t_{\mathcal M,\nu}$ for the value of $t$ under variable assignment $\nu$, when defined. We omit redundant subscripts. An \emph{extensional Henkin model}~\cite{Henkin50} is an interpretation in which every $t:\tau$ has a value in $D_\tau$ under every assignment and $J(\eqc_\tau)$ is the identity relation on $D_\tau$ for every $\tau$. A Henkin model is \emph{standard} if its frame is full.

\begin{lemma}[Negation and saturation]\label{lem:sign}
An acceptable set $H$ is unsaturated if and only if $\neg A\notin H$ for every sentence $A$. In that case $\bot\notin H$, and $(A=^o B)\in H$ implies $\{A,B\}\subseteq H$. A saturated acceptable set contains $\neg w$ for some Boolean parameter $w$.
\end{lemma}
\begin{proof}
By \cite[Lemmas~4.3(a,b) and~4.6(b)]{SB}, $\bot\notin H$, $\neg\top\notin H$, and any negated member forces saturation. If there are no negated members, $\neg\top$ is undecided and only the positive branch of $\ruleP$ is possible. If $H$ is saturated, it contains $\neg\bot$, that is, $I\ne K_\top$. By $\ruleW$ and $\ruleB$, $(w\ne\top)\in H$ for some Boolean parameter $w$. Since $\neg\top\notin H$, $\ruleN$ gives $\neg w\in H$.
\end{proof}

\section{The greatest set}\label{sec:core}
Let $D$ be the full frame with $D_\iota\equiv \{*\}$ \cite[Example~5.1]{BBK}. Put $k_\iota\coloneqq *$, $k_o\coloneqq \T$ and $k_{\sigma\to\tau}(a)\coloneqq k_\tau$. Define the standard model $\U\coloneqq(D,J)$ and the auxiliary interpretation $\Vaux\coloneqq(D,J^+)$ by
\[
\begin{aligned}
 J(p)\coloneqq k_\tau,\quad J^+(p)&\coloneqq k_\tau &&\text{for each parameter }p:\tau,\\
 J(\eqc_\tau)(a,b)&\equiv \T &&\Longleftrightarrow\quad a\equiv b,\\
 J^+(\eqc_\tau)(a,b)&\equiv \T &&\Longleftrightarrow\quad a\equiv k_\tau\quad\text{and}\quad b\equiv k_\tau.
\end{aligned}
\]
Put $\epsilon^+_\tau\coloneqq J^+(\eqc_\tau)$ and $\Hmax\coloneqq\{A\in\ct_o:\den A_{\Vaux}\equiv \T\}$.

\begin{lemma}\label{lem:lower}
$\Hmax$ is unsaturated and acceptable.
\end{lemma}
\begin{proof}
In $\Vaux$ Boolean equality is conjunction, so $\Vaux$ is not a Henkin model. Since $\den e_{\Vaux}\not\equiv k_{o\to o\to o}$ and $\den I_{\Vaux}\not\equiv k_{o\to o}$, both $\top$ and $\bot$ are false. Hence every $\neg A$ is false. This leaves $\neg\top$ undecided and gives $\ruleC$, $\ruleR$, $\ruleN$, $\ruleW$, $\ruleM$ and $\ruleD$. Conversion preserves values ($\ruleB$). The operands of a true equation have the same value, so replacement preserves truth ($\ruleS$). At $o$ both operands are true ($\ruleP$). At $\sigma\to\tau$ both functions take every argument to $k_\tau$ ($\ruleU$).
\end{proof}

\Needspace{12\baselineskip}
Fix $d\in\ct_\iota$ and define the closed terms
\[
 b_\iota\coloneqq d,\qquad b_o\coloneqq \bot,\qquad b_{\sigma\to\tau}\coloneqq \lambda x_\sigma.b_\tau .
\]
Consider four conditions on $H\subseteq\ct_o$.
\begin{equation}\label{eq:four}
\begin{array}{@{}ll@{}}
 \mathrm{(i)}   & \bot\notin H,\\
 \mathrm{(ii)}  & A\in H,\quad A\equiv_{\beta\eta}B\quad\Longrightarrow\quad B\in H,\\
 \mathrm{(iii)} & (A=^o B)\in H\quad\Longrightarrow\quad \{A,B\}\subseteq H,\\
 \mathrm{(iv)}  & (f=^{\sigma\to\tau}g)\in H\quad\Longrightarrow\quad
                    (f b_\sigma=^\tau g b_\sigma)\in H.
\end{array}
\end{equation}
Lemma~\ref{lem:sign}, $\ruleB$ and $\ruleU$ give \eqref{eq:four} for every unsaturated acceptable set.

\Needspace{7\baselineskip}
\begin{lemma}[Possible values]\label{lem:transfer}
Suppose $H$ satisfies \eqref{eq:four}. Let $\mathcal M\equiv (D,J')$ be an interpretation agreeing with $\U$ on parameters. Put $q_\tau\coloneqq J'(\eqc_\tau)$. If $q_\tau(k_\tau,k_\tau)\equiv \T$ for every $\tau$, then every member of $H$ is true in $\mathcal M$.
\end{lemma}
\begin{proof}
Following the possible-values method \cite{Andrews,Brown,BS}, define $R_\tau\subseteq\ct_\tau\times D_\tau$ by
\begin{align*}
 R_\iota(t,*)&\quad\text{for all }t\in\ct_\iota,\\
 R_o(A,v)&\quad\Longleftrightarrow\quad (A\in H\ \Longrightarrow\ v\equiv \T),\\
 R_{\sigma\to\tau}(f,F)&\quad\Longleftrightarrow\quad
 \forall u\in\ct_\sigma\;\forall a\in D_\sigma\,
 (R_\sigma(u,a)\Rightarrow R_\tau(fu,F(a))).
\end{align*}
By (ii) and induction on type these relations respect conversion. At each type
\begin{equation}\label{eq:tags}
 (\forall t\in\ct_\tau)\ R_\tau(t,k_\tau),\qquad
 (\forall v\in D_\tau)\ R_\tau(b_\tau,v).
\end{equation}
The first assertion follows by induction from the definition of $k_\tau$. For the second, the individual case is immediate and the Boolean case is (i). At type $\sigma\to\tau$ let $F\in D_{\sigma\to\tau}$ and $R_\sigma(u,a)$. By induction $R_\tau(b_\tau,F(a))$, and $b_{\sigma\to\tau}u\equiv_\beta b_\tau$.

We claim that
\begin{equation}\label{eq:rigid}
 (s=^\tau t)\in H,\quad R_\tau(s,a),\quad R_\tau(t,b)
       \quad\Longrightarrow\quad a\equiv k_\tau\quad\text{and}\quad b\equiv k_\tau .
\end{equation}
At $\iota$ there is only one value. At $o$ both terms belong to $H$ by (iii). At $\tau\equiv \sigma\to\rho$, (iv) gives $(s b_\sigma=t b_\sigma)\in H$. For every $v\in D_\sigma$, \eqref{eq:tags} and the definition of $R_{\sigma\to\rho}$ relate the two sides to $a(v)$ and $b(v)$. Induction at $\rho$ gives $a(v)\equiv k_\rho$ and $b(v)\equiv k_\rho$ for every $v$, as required.

Thus $R_{\tau\to\tau\to o}(\eqc_\tau,q_\tau)$. Indeed, given $R_\tau(s,a)$ and $R_\tau(t,b)$, the Boolean clause requires $q_\tau(a,b)\equiv \T$ whenever $(s=^\tau t)\in H$. This follows from \eqref{eq:rigid} and $q_\tau(k_\tau,k_\tau)\equiv \T$. For parameters use \eqref{eq:tags}.

Let $\theta$ be a closing substitution and $\nu$ a variable assignment with $R_\sigma(x\theta,\nu(x))$ for each $x:\sigma$ free in $t:\tau$. Then $R_\tau(t\theta,\den t_{\mathcal M,\nu})$ by induction on $t$ (cf.\ \cite[Lemma~3.3]{BS}). Use the hypothesis for variables and the preceding paragraph for constants. Application follows from the definition of $R_{\sigma\to\tau}$. For $\lambda x_\sigma.u$, extend $\theta,\nu$ at $x$ by any related pair $s,a$ and apply the induction hypothesis to $u$, using $\beta$-conversion. For a closed member of $H$ the Boolean clause now gives truth.
\end{proof}

Brown and Smolka \cite[Fig.~3 and Lemma~6.5]{BS09}, \cite[Fig.~4 and Lemma~7.5]{BS} use functional equations at every normal argument. Backes and Brown \cite[Proposition~8(3) and Lemma~9]{Backes} restrict the arguments to a set determined by the branch. For each input they obtain a term representing it. Here one term $b_\sigma$, fixed independently of $H$, is related to \emph{every} input by \eqref{eq:tags}, though it denotes just one value. Hence (iv) suffices, and \eqref{eq:rigid} permits $\epsilon^+_\tau$ as well as identity.

\Needspace{8\baselineskip}
\begin{theorem}\label{thm:main}
$\Hmax$ is the greatest set satisfying \eqref{eq:four} and the greatest unsaturated acceptable set. Moreover, $\U\models\Hmax$.
\end{theorem}
\begin{proof}
By Lemma~\ref{lem:lower}, $\Hmax$ is unsaturated and acceptable, hence satisfies \eqref{eq:four}. For any $H$ satisfying \eqref{eq:four}, Lemma~\ref{lem:transfer} with $q_\tau\equiv \epsilon^+_\tau$ gives $H\subseteq\Hmax$. Taking $H\equiv \Hmax$ and $q_\tau$ the identity relation gives $\U\models\Hmax$.
\end{proof}

The two classes need not coincide. For a parameter $p:o\to o$ the conversion closure of $\{p=p,\ p\bot=p\bot,\ p\bot\}$ satisfies \eqref{eq:four} but omits $p\top=p\top$, contrary to $\ruleU$.

\Needspace{10\baselineskip}
\section{Extensions and categoricity}\label{sec:extensions}
Each clause of \eqref{eq:four} is needed for $H\subseteq\Hmax$. On omitting (i), (ii), (iii) or (iv) take, respectively, $\ct_o$, $\{I\bot\}$, the conversion class of $\bot=^o\bot$ or that of $\top$. Syntactically $I\bot$ is an application of $I$. In the last two examples the head equality and its type are fixed in normal form. Each set satisfies the remaining clauses and contains a sentence false in $\Vaux$.

In $\Hmax$ clause (iv) is reversible. For closed $f,g:\sigma\to\tau$ we have
\[
 (f=g)\in\Hmax\quad\Longleftrightarrow\quad(f b_\sigma=g b_\sigma)\in\Hmax .
\]
For the converse use the relations in the proof of Lemma~\ref{lem:transfer} with $H\equiv \Hmax$ and interpretation $\Vaux$. The induction on terms, \eqref{eq:tags} and the definition of $R_{\sigma\to\tau}$ give $R_\tau(f b_\sigma,\den f_{\Vaux}(a))$ for every $a\in D_\sigma$, and similarly for $g$. By \eqref{eq:rigid} both functions are constantly $k_\tau$, as required.

Write $\step$ for one application of (ii), (iii) or (iv), and $\step^*$ for its reflexive transitive closure.

\begin{corollary}[Single-sentence obstruction]\label{cor:decision}
A set $S$ of sentences has an unsaturated acceptable extension if and only if $S\subseteq\Hmax$. For each sentence $A$,
\[
                 A\notin\Hmax\quad\Longleftrightarrow\quad A\step^*\bot .
\]
Thus $S$ has such an extension if and only if each singleton subset does. For finite $S$ in an effective signature this is decidable.
\end{corollary}
\begin{proof}
The first assertion is Theorem~\ref{thm:main}. The set of sentences reachable from $A$ satisfies (ii)--(iv). If it omits $\bot$, it is contained in $\Hmax$ by the theorem. Conversely, $\Hmax$ is closed under $\step$ and omits $\bot$. For decidability evaluate the members of $S$ in $\Vaux$ on finite type domains.
\end{proof}

For example, with $P\coloneqq (\bot=^o\bot)$ we have $\top\step(e\bot=e\bot)\step(P=^o P)\step P\step\bot$.

\begin{elimination}[Elimination of replacement]
Let $\operatorname{Cl}(S)$ be the closure of $S$ under (ii), (iii), functional instantiation at arbitrary closed arguments and replacement. Then
\[
 \bot\in\operatorname{Cl}(S)\quad\Longleftrightarrow\quad A\step^*\bot\ \text{for some }A\in S.
\]
\end{elimination}
\begin{proof}
Every step is allowed in $\operatorname{Cl}(S)$. If no $A\in S$ reaches $\bot$, Corollary~\ref{cor:decision} gives $S\subseteq\Hmax$. Since $\Hmax$ is closed under all four rules, $\operatorname{Cl}(S)\subseteq\Hmax$ and $\bot\notin\operatorname{Cl}(S)$.
\end{proof}

To decide reachability of $\bot$, start at $\nf A$. Stop at $\bot$, branch at a Boolean equation by (iii) and take the sole instance (iv) at a functional equation. Normalize each successor. All other forms are terminal. This suffices since $\nf{s=t}\equiv(\nf s=\nf t)$ and conversion respects application.

Give each $\eqc_\tau$ weight $1+n$ for $\tau\equiv \sigma_1\to\cdots\to\sigma_n\to\alpha$ with $\alpha$ a base type. Ignore occurrences inside $\bot$ and $\nf d$. Projection removes the head weight and (iv) lowers it by one. Applying a normal term to $\nf{b_\sigma}$ adds no weight. For an abstraction the initial contraction substitutes copies of $\nf{b_\sigma}$ into its normal body. Each further $\beta$-redex applies a vacuous abstraction from $\nf{b_\sigma}$ and discards its argument. The ignored subterms are closed normal forms of base type, and $\eta$-contraction adds no constants. The search terminates since it branches finitely and the total weight strictly decreases.

\begin{lemma}[Finite definability]\label{lem:finite}
In an extensional Henkin model with one individual, every type domain is finite, every value is denoted by a closed term, and every functional domain is full.
\end{lemma}
\begin{proof}
At the base types use $d$, $\bot$ and $\top$. Conjunction is defined as in \cite[\S4]{SB} by
\[
 A\land B\coloneqq (\lambda F.F\top\top)=(\lambda F.FAB),\qquad F:o\to o\to o.
\]
If either operand is false, a projection distinguishes the two functions. Negation is complement and disjunction follows by duality. To select between $u,v:\tau$ according to $b:o$, use $(b\land u)\lor(\neg b\land v)$ at $o$, use $d$ at $\iota$, and select pointwise at function types.

Suppose the lemma holds at $\sigma,\rho$. For any function $f:D_\sigma\to D_\rho$, test an argument for equality with each of the finitely many named inputs and select a term denoting the corresponding output. Abstracting the argument gives a closed term denoting $f$. Thus $D_{\sigma\to\rho}$ is full and finite. For standardness of finite models of Andrews's $\mathcal Q_0$ see \cite[Theorem~5404]{AndrewsBook}, and for definability at propositional types see \cite{Henkin63} and \cite[Proposition~4]{KS}.
\end{proof}

\Needspace{12\baselineskip}
\begin{corollary}[Categoricity]\label{cor:cat}
Up to typed isomorphism, $\U$ is the unique extensional Henkin model of $\Hmax$ and hence the only one common to all unsaturated acceptable sets. The closed Henkin consequences of $\Hmax$ form $\Th(\U)$, the set of sentences true in $\U$.
\end{corollary}
\begin{proof}
Put $t_\iota\coloneqq d$, $t_o\coloneqq (d=^\iota d)$ and $t_{\sigma\to\tau}\coloneqq \lambda x_\sigma.t_\tau$. In $\Vaux$ these terms denote $k_\tau$, so $\Hmax$ contains
\begin{equation}\label{eq:cat}
 (\lambda x_\iota.x)=(\lambda x_\iota.d),\qquad
 p=^\tau t_\tau\quad(p:\tau\text{ a parameter}).
\end{equation}
The first equation forces every individual to equal the value of $d$. Lemma~\ref{lem:finite} then determines all domains. Since $d=^\iota d$ is true, the other equations fix each parameter at $k_\tau$. Thus every Henkin model of $\Hmax$ is isomorphic to $\U$. By Theorem~\ref{thm:main}, $\U\models\Hmax$ and $\Hmax$ is the union of the unsaturated acceptable sets.
\end{proof}

With finitely many parameters, \eqref{eq:cat} is a finite categorical subset of $\Hmax$. For effective signatures, evaluation in $\U$ decides $\Th(\U)$. Since $\top\notin\Hmax$, we have $\Hmax\subsetneq\Th(\U)$.

For a syntactic example of a categorical acceptable set, take all sentences whose normal form has a parameter head or is an equation at a type ending in $\iota$. No negation belongs. Functional instantiation preserves the final type. For replacement, normalize the Boolean context with a variable at the designated occurrence. The variable has type ending in $\iota$, so it cannot head the normal form. Both substitutions preserve the head and its type. This proves acceptability. The first equation of \eqref{eq:cat} forces one individual. Each parameter ending in $o$ gives a true sentence at every tuple of closed arguments. By Lemma~\ref{lem:finite} these name all tuples, fixing every parameter.

\begin{proposition}[Maximality]\label{prop:witness}
An acceptable $H$ is unsaturated if and only if $\U\models H$. Over $\Sigma$, $\Hmax$ has no proper acceptable extension. After adjoining names for the elements of $\U$, it has a saturated acceptable extension.
\end{proposition}
\begin{proof}
Theorem~\ref{thm:main} gives the forward implication. A saturated acceptable set contains $\neg w$ for some Boolean parameter $w$ by Lemma~\ref{lem:sign}. Every such $w$ is true in $\U$ and belongs to $\Hmax$. Thus a saturated acceptable set is neither true in $\U$ nor an extension of $\Hmax$. Greatestness gives maximality. In the expanded signature take the full truth set of $\U$. It is saturated and satisfies the equality and Boolean rules. Unequal functions differ at a named argument, giving $\ruleW$. Opposite truth values give $\ruleM$, and distinct outputs of a common head require distinct arguments at some position, giving $\ruleD$.
\end{proof}

If $\ct_\iota\equiv \varnothing$, model existence can fail. Put $\delta\coloneqq \iota\to o$ and take all sentences whose normal form has head $\eqc_\delta$. Conversion preserves membership and $\ruleU$ is vacuous. For $\ruleS$, replace the designated occurrence by a fresh $z:\delta$ and normalize. The head of the resulting context cannot be $z$, since substituting $\lambda x_\iota.\top$ for $z$ in its argument would give a closed individual term. Hence the constant head survives both substitutions. No member is a negation or an equation at $o$. Thus the set is acceptable and leaves $\top$ undecided. Yet it contains $(\lambda x_\iota.\top)=(\lambda x_\iota.\bot)$, false in every Henkin model since $D_\iota\not\equiv\varnothing$.

\section{The presentations of Brown and BBK}\label{sec:brown}
\subsection{External positivity}
For any object signature $S$, Brown assumes parameters at every type. Boolean object terms are propositions. External equality, truth, negation, disjunction and universal quantification are available independently of $S$ \cite[Remark~2.1.2 and Definition~2.1.20]{Brown}. We mark external symbols with a dot. For a Boolean term $A$, obtain $A^\#$ by replacing its logical head, if any, by the corresponding external symbol. Brown's extensional Hintikka sets are closed under normalization and passage from $A$ to $A^\#$ \cite[Definitions~2.1.38, 5.5.1 and~5.5.4]{Brown}.

Call such a set $K$ \emph{positive} if $\dot\neg P\notin K$ for every closed proposition $P$, and \emph{saturated} if $P\in K$ or $\dot\neg P\in K$ for each such $P$. For distinct Boolean parameters $p,q$, both $\{p\}$ and $\{\dot\neg p\}$ leave $q$ undecided. Thus the unsaturated sets have no greatest member.

\begin{proposition}\label{prop:brownunion}
For each $S$ there is a greatest positive Brown Hintikka set $B_S$. If $S$ contains primitive negation and all typed equalities, $B_S$ is categorical for the standard model with one individual and parameter values $k_\tau$.
\end{proposition}
\begin{proof}
Each applicable rule of \cite[Definition~5.5.1]{Brown} has one principal member. A set containing it supplies the conclusion, including any required disjunct. Thus the union of all positive sets is positive.

Fix an individual parameter $a$. For each parameter $p:\sigma_1\to\cdots\to\sigma_m\to o$, including $m\equiv 0$, the union contains
\[
 \dot\forall x_\iota\,(x\mathbin{\dot=}a),\qquad
 \dot\forall x_1\cdots\dot\forall x_m\,p x_1\cdots x_m.
\]
These propositions with their closed instances and normalizations form a positive set. The matrices yield individual equations or parameter-headed terms. By \cite[Theorem~5.7.17]{Brown}, $B_S$ has an extensional model. Since $S$ contains negation, every such model is isomorphic to a two-valued Henkin model \cite[Corollary~3.5.7]{Brown}. The first proposition forces one individual. Lemma~\ref{lem:finite} gives full function spaces, and the remaining propositions fix each parameter ending in $o$. Types ending in $\iota$ have only one value.
\end{proof}

Steen's replacement rule $\ruleS$ has two positive premises. For distinct individual parameters $a,b,c$ take the conversion closures of $\{a=b,b=b\}$ and $\{b=c,c=c\}$. Each is unsaturated and acceptable. Normalize the context with a variable at the designated occurrence. Substitution of an individual name preserves normal form, so only the endpoints can change. Each list is closed under these replacements, but their union omits $a=c$.

\subsection{Possible values}
Fix a positive Brown set $K$. Brown defines a partial equivalence relation on the possible values at each type $\tau$ \cite[Definitions~5.6.1, 5.7.2, 5.7.7 and~5.7.9]{Brown}. Let $Q_\tau$ consist of the classes $[x]$ of self-related values $x$. Each value bears a normal closed term as tag. A tag represents a class if some member bears it.

A Boolean tag $A$ admits truth if $\dot\neg A\notin K$, falsity if $A\notin K$. Boolean classes are determined by truth value. An individual tag represents a maximal compatible set containing it. At a function type, a value tagged $G$ maps values tagged $A$ to values tagged $\nf{GA}$. Two such values are related if they send related inputs to related outputs.

\begin{lemma}\label{lem:brownquot}
Suppose some normal closed Boolean term $b$ is absent from $K$. Then $Q_\tau$ is isomorphic to $D_\tau$, compatibly with application. Every tag at $\tau$ represents $k_\tau$, and some tag represents every value in $D_\tau$. If $(\nf A\mathbin{\dot=}\nf B)\in K$ with $A,B:\tau$, every possible value of either operand is self-related and represents $k_\tau$.
\end{lemma}
\begin{proof}
In the absence of external disequalities the set of all closed individual terms is the unique maximal compatible set. Every Boolean tag admits truth and $b$ admits both values. For the required tags take an individual parameter $e_\iota$ and put $e_o\coloneqq b$.

At type $\sigma\to\tau$, a self-related value induces a function on classes. Two such values are related precisely when their functions agree. Put $e_{\sigma\to\tau}\coloneqq \nf{\lambda x_\sigma.e_\tau}$. Given $f:D_\sigma\to D_\tau$, choose a representative $r(v)$ tagged $e_\tau$ for each $v\in D_\tau$. Send a self-related $x$ to $r(f([x]))$ and every other input to $r(k_\tau)$. This map has the required output tags and represents $f$ at $e_{\sigma\to\tau}$. For an arbitrary tag $G:\sigma\to\tau$, send each input tagged $A$ to a representative of $k_\tau$ tagged $\nf{GA}$, which exists by induction. This gives $k_{\sigma\to\tau}$ at $G$.

For the asserted external equation, every possible value of either operand is related to every possible value of the other \cite[Lemma~5.7.14]{Brown}. Choose a representative of $k_\tau$ at the opposite tag. Symmetry and transitivity give the assertion.
\end{proof}

Assign each parameter of type $\tau$ a representative of $k_\tau$ bearing its tag. Brown's proof \cite[Theorems~4.2.11, 5.7.16 and~5.7.17]{Brown} gives a model of $K$. By Lemma~\ref{lem:brownquot} all such quotients have the same full frame and parameter values, with identity for equality. With object negation $n$ take $b\coloneqq np$ for any Boolean parameter $p$, since $(np)^\#\equiv \dot\neg p$.

For $S\equiv \varnothing$ all closed Boolean terms together with $\dot\forall x_o.\,x$ form a positive set without a two-valued model. All instances belong and no object term has a logical head.

\Needspace{8\baselineskip}
\subsection{Restriction to the equational language}
Let $S$ consist of negation $n$ and the typed equalities, with all parameters of $\Sigma$ available. The inclusion $j$ of the equational language into Brown's object language retains the lambda definition of negation.

\Needspace{10\baselineskip}
\begin{corollary}\label{cor:browntrace}
$\Hmax\equiv \{A\in\ct_o:j(A)\in B_S\}$.
\end{corollary}
\begin{proof}
Obtain $t^\flat$ from an object term $t$ by replacing $n$ by $\lambda p_o.(p=^o\bot)$ and each extra parameter of type $\tau$ by $b_\tau$. This adapts \cite[\S5]{SB} to Brown's full parameter stock \cite[Remark~2.1.2]{Brown}. For unsaturated acceptable $H$ let $K_H$ consist of the closed Boolean terms $A$ with $A^\flat\in H$ and the closed external equations $s\mathbin{\dot=}t$ with $(s^\flat=t^\flat)\in H$.
The translation preserves conversion and commutes with substitution, so $\ruleB$ gives closure under normalization. Each object equation in $K_H$ has its external counterpart there. Lemma~\ref{lem:sign} excludes $nA$ and gives both operands of each external Boolean equation. For a functional equation apply $\ruleU$ at the image of the given argument. Thus $K_H$ is positive. Since $j(A)^\flat\equiv A$, we have $j(H)\subseteq K_H\subseteq B_S$. Take $H\equiv \Hmax$.

Conversely, let $K$ be positive over $S$. Put
\[
 T_K\coloneqq \{A\in\ct_o : (\nf{j(A)})^\#\in K\}.
\]
We verify \eqref{eq:four}, identifying embedded terms with their images. If $\bot\in T_K$, then $(I\mathbin{\dot=}K_\top)\in K$. Instantiate at $np$ for a Boolean parameter $p$ and normalize. This gives $(np\mathbin{\dot=}\top)\in K$. Positivity forces both operands into $K$, whence $\dot\neg p\in K$, a contradiction. Thus (i) holds. Normal forms give (ii). If $(s=^\tau t)\in T_K$, then $(\nf s\mathbin{\dot=}\nf t)\in K$. At $o$ positivity gives $\nf s,\nf t\in K$, so the head rule gives $(\nf s)^\#,(\nf t)^\#\in K$, proving (iii). At $\tau\equiv \sigma\to\rho$ instantiate at $b_\sigma$ and normalize. This gives $(\nf{s b_\sigma}\mathbin{\dot=}\nf{t b_\sigma})\in K$, proving (iv).

Thus $T_K\subseteq\Hmax$ by Theorem~\ref{thm:main}. If $j(A)\in K$, normalization and the head rule give $A\in T_K$. Take $K\equiv B_S$.
\end{proof}

For each unsaturated acceptable $H$ we have $j(H)\subseteq K_H\subseteq B_S$. Apply Brown's model existence theorem \cite[Theorem~5.7.17]{Brown} once to $B_S$. By Proposition~\ref{prop:brownunion} the reduct is isomorphic to $\U$. Alternatively, apply Brown's construction to each $K_H$ separately. By Lemma~\ref{lem:brownquot} all the quotients have the same full frame and admit the same parameter values $k_\tau$. Both arguments give $H\subseteq\Th(\U)$. The sharper bound $T_K\subseteq\Hmax$ for every positive $K$ uses Theorem~\ref{thm:main}.

\subsection{The primitive language of BBK}
BBK take negation, disjunction and the universal quantifiers $\Pi_\sigma:(\sigma\to o)\to o$ as primitive \cite[\S2.1]{BBKR}. They prove model existence for saturated sets \cite[Theorem~6.33]{BBK} and for acceptable sets in their extensional class $\mathrm{Hint}_{\beta fb}$ \cite[Theorem~8.12]{BBKR}. Even for the empty set, the latter construction gives distinct individual classes for $\{a\}$ and $\{b\}$ when $a,b:\iota$ are distinct parameters \cite[Definition~8.7]{BBKR}. The construction for $\xi$-functionality also depends on the given set \cite[Theorems~12--14]{BBKxi}.

A single saturated class extends all acceptable abstract consistency classes in $\mathrm{Acc}_{\beta fb}$ \cite[Theorem~6.4]{BBK09}. Joint consistency of their members does not follow. For distinct Boolean parameters $p,q$, the $\beta$-conversion closures of $\{p\}$ and $\{\neg p\}$ are acceptable and leave $q$ undecided. Thus the unsaturated sets have neither a greatest member nor a common model.

\Needspace{6\baselineskip}
\begin{proposition}\label{bbk:positive}
The acceptable sets in $\mathrm{Hint}_{\beta fb}$ \cite[\S2.3 and Definition~6.1]{BBKR} omitting all $\neg A$ have a greatest member $G$ with a standard model on any nonempty individual domain.
\end{proposition}
\begin{proof}
Only $\beta$-conversion, positive disjunction and universal instantiation apply. Each has one principal member, so the union $G$ of all such sets is acceptable.

Use full function spaces over $D_\iota\equiv X$ and $\{\F,\T\}$ with the usual logical operations. Choose $k_\iota\in X$ and interpret parameters by $k_\tau$ as before. Use the relations of Lemma~\ref{lem:transfer} with $H\equiv G$, relating each individual term to every element of $X$. They respect $\beta$-conversion. For \eqref{eq:tags} use an individual parameter $b_\iota$, $b_o\coloneqq \neg p$ and $b_{\sigma\to\tau}\coloneqq \lambda x_\sigma.b_\tau$. The same induction applies since $\neg p\notin G$.

In the term induction the clause for $\neg$ is vacuous. If $(A\lor B)\in G$, one disjunct belongs to $G$ and is related only to $\T$. If $\Pi_\sigma F\in G$ and $R_{\sigma\to o}(F,f)$, then $F b_\sigma\in G$. Since $R_\sigma(b_\sigma,v)$ for every $v\in D_\sigma$, $f$ is constantly $\T$. Hence every member of $G$ is true.
\end{proof}

\Needspace{5\baselineskip}
The proof also applies to an auxiliary interpretation with negation constantly false. Its truth set contains $G$, omits every $\neg A$ and is acceptable by conversion, disjunction and universal instantiation. Hence it equals $G$. For singleton $X$ this gives a membership test by evaluation on finite domains.

In Steen's presentation the first equation of \eqref{eq:cat} forces a singleton individual domain. In BBK's language any Leibniz equation $\Pi_{\tau\to o}(\lambda P_{\tau\to o}.\neg(Ps)\lor Pt)$ forces saturation \cite[Theorem~6.5]{BBKR}. The same holds in their presentation with primitive equality, where membership of $s=^\tau t$ requires membership of the corresponding Leibniz equation \cite[Definitions~6.19--6.20]{BBK}. See also \cite[\S5, footnote~4]{SB}.

In the table, positivity excludes outermost negation, external in Brown's case. Brown's signature is that of Corollary~\ref{cor:browntrace}. The last column gives the individual cardinalities admitted by the greatest positive set.
\begin{center}
\begin{tabular}{@{}lccc@{}}
\toprule
Presentation & Greatest unsaturated set & Greatest positive set & $|D_\iota|$\\
\midrule
Steen & yes & yes & $1$\\
Brown & no & yes & $1$\\
BBK & no & yes & arbitrary nonzero\\
\bottomrule
\end{tabular}
\end{center}

\section*{Acknowledgments}
OpenAI's Codex (GPT-6.2 Astra and GPT-6.3 Astra) was used for literature research, assessing and clarifying proof constructions, comparing the proofs with the constructions from cited references, preparing an initial draft of the manuscript, and improving the manuscript's presentation quality (spelling, grammar, clarity, notational consistency) after manual consolidation.

\end{document}